\documentclass[11pt,reqno]{amsart}
\usepackage[T1]{fontenc}
\usepackage{lmodern}
\usepackage{amsmath,amssymb,amsthm}
\usepackage{microtype}
\newtheorem{theorem}{Theorem}[section]
\newtheorem{lemma}[theorem]{Lemma}
\newtheorem{proposition}[theorem]{Proposition}
\newtheorem{corollary}[theorem]{Corollary}
\theoremstyle{remark}
\newtheorem{remark}[theorem]{Remark}
\title{One-cycles on rationally connected varieties}
\author{Wenchuan Hu}
\author{Peihan Wu}
\address{School of Mathematics, Sichuan University, Chengdu 610064, P. R. China}
\email[Wenchuan Hu]{wenchuan@scu.edu.cn,huwenchuan@gmail.com}
\email[Peihan Wu]{3119567113@qq.com}

\date{\today}
\usepackage[hidelinks,bookmarksnumbered]{hyperref}
\begin{document}

\begin{abstract}
Let $X$ be a smooth projective rationally connected complex variety.
We show that integral rational curves generate $H_2(X,\mathbb Z)$,
including its torsion, by computing the signed class of each disk in
a holomorphic replacement. For families, subtracting the bubbles at
changes of the local sphere gives a continuous family of algebraic
one-cycles. This identifies one-cycles modulo algebraic equivalence with
$H_2(X,\mathbb Z)$ and yields surjectivity of the integral Lawson cycle
map in degrees three and four. 
\end{abstract}
\maketitle

\tableofcontents

\section{Introduction}
Let \(X\) be a smooth projective rationally connected complex variety of
dimension \(d\). Every class in \(H_2(X^{\mathrm{an}},\mathbb Z)\) has
a positive multiple represented by an algebraic one-cycle. Soul\'e and
Voisin asked whether the class itself is always algebraic
\cite[\S 2, p.~113]{SouleVoisin}. Under Poincar\'e duality this is the
degree \(2d-2\) part of Voisin's question about the integral Hodge
conjecture in degrees \(4\) and \(2d-2\)
\cite[Question~16]{VoisinQuestion}. H\"oring
and Voisin restated the curve case in \cite[Question~1.3]{HV}.
Koll\'ar asked whether rational curves generate \(H_2(X^{\mathrm{an}},\mathbb Z)\)
\cite[Question~3(1)]{KollarCurves}. Tian and Zong proved that rational
curves generate \(\operatorname{CH}_1(X)\) \cite[Theorem~1.3]{TZ}.
Thus Koll\'ar's question is equivalent to surjectivity of the integral
cycle class map for one-cycles.

\begin{theorem}\label{thm:main}
Let \(X\) be a smooth projective rationally connected variety over
\(\mathbb C\) of dimension \(d\geq 1\). Then the integral cycle class map
\[
   \operatorname{cl}_X\colon \operatorname{CH}_1(X)
      \longrightarrow H^{2d-2}(X^{\mathrm{an}},\mathbb Z)
\]
is surjective. More precisely, \(H_2(X^{\mathrm{an}},\mathbb Z)\) is
generated by the fundamental classes of integral rational curves in \(X\).
\end{theorem}

Here homology and cohomology are singular, and the cycle class of an
integral curve is the Poincar\'e dual of the pushforward of the
complex-oriented fundamental class of its normalization. For \(d\geq 2\),
rational connectedness implies \(H^{2,0}(X)=0\). Indeed, a holomorphic
two-form restricts to zero as a section of \(\bigwedge^2 R^*\Omega_X^1\)
on each very free curve \(R\), and deformations of such curves cover a
dense open subset. Hard Lefschetz carries \(H^2(X^{\mathrm{an}},\mathbb Q)\)
onto \(H^{2d-2}(X^{\mathrm{an}},\mathbb Q)\) by multiplication by the
\((d-2)\)-nd power of an ample class. The Lefschetz \((1,1)\) theorem
therefore gives surjectivity with rational coefficients. Every integral
class in degree \(2d-2\) is a Hodge class, including torsion classes,
whose complexification is zero. When \(d=1\), the target is \(H^0(X,\mathbb Z)\)
and the fundamental class of the rational curve \(X\) gives its generator.
The integral question asks for the index of the curve classes in the
free quotient of \(H_2\) and for the torsion classes in the image.

Voisin proved the integral Hodge conjecture for curves on uniruled
threefolds \cite[Theorem~2]{VoisinThree}. H\"oring and Voisin proved
surjectivity for smooth Fano fourfolds and for smooth Fano fivefolds of
index two \cite[Theorem~1.7(ii),(iii)]{HV}. For smooth Fano \(d\)-folds of
index \(d-3\), Floris obtained the result for \(d\geq8\)
\cite[Theorem~1.4]{Floris}, and Liu completed this case
for all \(d\geq4\)
\cite[Corollary~1.3]{JieLiu}. In dimension four,
Theorem~\ref{thm:main} gives algebraicity in degree six for every smooth
projective rationally connected fourfold, without a positivity assumption
on its anticanonical divisor. In arbitrary dimension, Voisin deduced
surjectivity from the Tate conjecture for divisors on smooth projective
surfaces over finite fields \cite[Theorem~1.6]{VoisinCurve}.

Write $Z_1(X)$ for the topological group of signed algebraic one-cycles
and $A_1(X)$ for one-cycles modulo algebraic equivalence. The Lawson
cycle map sends a family of cycles to the homology class that it sweeps,
\[
 \Phi_{1,k}:L_1H_k(X)=\pi_{k-2}(Z_1(X),0)
       \longrightarrow H_k(X^{\rm an},\mathbb Z),\qquad k\ge2.
\]
In degree two the source is $A_1(X)$. Under the hypotheses of
Theorem~\ref{thm:main}, we obtain the following further results.

\begin{enumerate}
\item \emph{The integral curve lattice}
(Corollaries~\ref{cor:curve-lattice} and~\ref{cor:dual-cycles}).
Intersection with line bundles identifies integral one-cycles modulo
numerical equivalence with $\operatorname{Hom}(\operatorname{Pic}(X),\mathbb Z)$.
The map from $H_2(X^{\rm an},\mathbb Z)$ to this lattice has kernel
$H_2(X^{\rm an},\mathbb Z)_{\rm tors}$. Every functional on
$\operatorname{Pic}(X)$ is realized by an integral linear combination
of rational curves.

\item \emph{Families of one-cycles} (Theorem~\ref{thm:signedconseq}).
The map $A_1(X)\to H_2(X^{\rm an},\mathbb Z)$ is an isomorphism,
so $\operatorname{Griff}_1(X)=0$. The maps $\Phi_{1,3}$ and $\Phi_{1,4}$
are surjective, and $\operatorname{im}\Phi_{1,k}$ contains every
spherical class for $k\ge2$. Every class in $H_4(X^{\rm an},\mathbb Z)$
is swept out by a continuous family of effective one-cycles of constant
degree over a closed oriented real surface.

\item \emph{Filling a prescribed loop.}
Suppose $\dim X\ge3$. Let $u_t:C\to X$ be a smooth loop of holomorphic
maps from a fixed smooth connected projective curve, with
$H^1(C,u_t^*T_X)=0$ for every $t$. If $u_*[S^1\times C]=0$ in
$H_3(X^{\rm an},\mathbb Z)$, the loop $t\mapsto(u_t)_*[C]$ bounds a
continuous disk in $Z_1(X)$ (Theorem~\ref{thm:fixedcurvefill}). The source
may also be a smooth bundle $\mathcal C\to S^1$ of connected compact
Riemann surfaces with holomorphic double covers $C_t\to\mathbb P^1$
varying smoothly over a fixed target. Here $u:\mathcal C\to X$ is smooth
and fibrewise holomorphic, $H^1(C_t,u_t^*T_X)=0$ for every $t$, and
$u_*[\mathcal C]=0$ (Corollary~\ref{cor:doublecurvefill}).

For a fixed $C$, Proposition~\ref{prop:relative-curve-fill} gives a
relative statement in any dimension. Suppose $u_t$ bounds a smooth
disk of maps $s_t$ that is radially stationary on a boundary collar
and holomorphic near an effective divisor $D$ on a common neighborhood.
If $H^1(C,u_t^*T_X(-D))=0$ on the boundary and
$\chi(C,s_t^*T_X(-D))>0$ on the disk, the cycle loop bounds a disk
in $Z_1(X)$ whose corrected main maps agree with $s_t$ along $D$.

\item \emph{Families with prescribed first jets}
(Proposition~\ref{prop:v10-generic-jets}).
If $\dim X\ge2$, there is a nonempty $\mathbb C^*$-invariant Zariski
open $U\subset T_X$ disjoint from the zero section and a family of
very free rational curves parametrized by a smooth variety $P$.
Its first-jet evaluation $e:P\to U$ is smooth and surjective with
geometrically irreducible fibres. Every smooth loop in $U$ lifts to a
smooth loop in $P$.

\item \emph{The index of product-family traces}
(Proposition~\ref{prop:v9-fixed-sphere-index}).
For $1\le r\le n$, the traces $F_*(\alpha\times[S^2])$ from continuous
maps $F:B\times S^2\to\mathbb P^n$, with $B$ a finite CW complex and
$\alpha\in H_{2r-2}(B,\mathbb Z)$, generate precisely
$r\mathbb Z[\mathbb P^r]$ in $H_{2r}(\mathbb P^n,\mathbb Z)$.
Algebraic maps $\mathbb P^{r-1}\times\mathbb P^1\to\mathbb P^n$
already generate this subgroup. In particular, product families have
index two in $H_4(\mathbb P^2,\mathbb Z)$.
\end{enumerate}

The proof of Theorem~\ref{thm:main} computes the change of an integral
homology class under a holomorphic disk replacement. For a family of
maps, a local replacement sphere can disappear as its scale tends to
zero. The main cycles then converge in the flat topology to the
limiting main cycle plus the bubble. Subtracting the active bubble
with its complex orientation gives a continuous signed family
(Lemma~\ref{lem:signed-param}).

\section{Compact holomorphic replacement}\label{sec:jets}

Write $\Sigma=\mathbb P^1(\mathbb C)$, with its complex orientation, and let
$w$ be the standard affine coordinate at $0$. We use the following first-jet
property for a compact complex manifold $Y$. For every $(x,b)\in TY$ there
are a neighborhood $P\subset TY$ of $(x,b)$ and a jointly holomorphic map
\begin{equation}\label{eq:jet}
 G:\Sigma\times P\longrightarrow Y,\qquad
 G(0;x',b')=x',\quad \partial_wG(0;x',b')=b'.
\end{equation}

\begin{lemma}[Du--Guo--Xie]\label{lem:jet}
If $X$ is smooth, projective and rationally connected over $\mathbb C$,
then its analytification satisfies \eqref{eq:jet}, including at zero
tangent vectors.
\end{lemma}

This is \cite[Proposition~3.5]{DGX} for a point base. It follows from
Koll\'ar's finite-jet theorem
\cite[Definition--Theorem~2.1(5)]{KollarFund} and smoothness of first-jet
evaluation at a sufficiently free rational curve. We use this result
in the form stated above.
\begin{proposition}\label{prop:graft}
Let \(Y\) be a smooth projective complex manifold with the first-jet sphere
families described above and let \(s:\Sigma\to Y\) be smooth,
where \(\Sigma=\mathbb P^1(\mathbb C)\). Suppose there are a holomorphic
vector bundle \(V\) on \(\Sigma\) with \(H^1(\Sigma,V)=0\) and a smooth
complex-linear bundle isomorphism \(J:V\to s^*TY\).
There is a smooth map \(s_\theta:\Sigma\to Y\) homotopic to a
holomorphic map \(f:\Sigma\to Y\). The following conditions describe
the restriction of \(s_\theta\) to the disks and their complement.

There are finitely many disjoint closed coordinate disks \(D_i^+\),
with centered coordinates \(\zeta_i\), and concentric cores \(D_i^-\),
where \(D_i^\pm=\{|\zeta_i|\leq\sigma_i\pm h_i\}\) and
\(0<h_i<\sigma_i/4\). The maps \(s_\theta\) and \(s\) agree off
the disks and on their outer collars. In a target coordinate ball
\(B_i\subset Y\) lie both \(s(D_i^+)\) and
\(s_\theta(D_i^+\setminus\operatorname{int}D_i^-)\).
On \(D_i^-\) the map \(s_\theta\) has the form \(H_{i,1}\), where
\[
 H_{i,t}(\zeta_i)
   =G_i(\sigma_i^2/\zeta_i\,;\,m_i+t a_i\zeta_i,b_i),
 \qquad 0\leq t\leq 1 .
\]
Here the point and tangent parameters are written in target coordinates,
and the argument at \(\zeta_i=0\) is \(\infty\). Each \(H_{i,t}\)
maps \(\partial D_i^-\) into \(B_i\). The holomorphic sphere
\(g_i(w)=G_i(w;m_i,b_i)\) maps
\(\{|w|\leq\sigma_i^2/(\sigma_i-h_i)\}\) into \(B_i\).
\end{proposition}
\begin{proof}
Apply the construction in \cite[proof of Theorem~7.1]{DGX} to the
projection \(\Sigma\times Y\to\Sigma\), the section \(z\mapsto(z,s(z))\),
and the bundle \(V\) with the specified smooth identification. Take the
divisor and the compact interpolation and approximation sets empty.
The vertical first-jet families are the given families in \(Y\), taken
constant in the base coordinate. In each chosen source frame, expand
the local addition at a disk centre as
\(m(q)+a(q)\zeta+b(q)\bar\zeta+O(|\zeta|^2)\), with \(q\) the bundle
coordinate. The prepared core of \cite[Lemma~5.1, (5.4)]{DGX} then has
second coordinate
\[
 H(\zeta,q)=G(\sigma^2/\zeta;m(q)+a(q)\zeta,b(q)).
\]
Shrink the frame and jet charts before choosing the finite disks so that
the original image, all interpolating values on the thin annulus, and
the values with \(|w|\leq2\sigma\) and point parameter
\(m(0)+t a(0)\zeta\) lie in one convex coordinate ball.
This is possible by continuity at \(w=0\) and compactness of
the interval of \(t\). The uniform thin-annulus and covering estimates
are \cite[Lemma~5.2 and proof of Theorem~7.1, Steps~2--5]{DGX}.

In that proof, (7.10) bounds the solution \(v_r\) in each assigned
parameter ball. In the three formulas of Step~6 substitute \(t v_r\)
for \(v_r\), \(0\leq t\leq1\). The balls are star-shaped and both collar
identities hold for every parameter, giving a continuous homotopy.
At \(t=1\) Step~6 gives the holomorphic section. At \(t=0\) its second
coordinate agrees with \(s\) on the exterior and with \(H(\zeta,0)\)
on each core. The core radius in the cited construction is
\(\sigma-h\) with \(h=\sigma^{3/2}<\sigma/4\); hence its boundary lies
in the prescribed chart throughout the deformation
\(a(0)\zeta\mapsto t a(0)\zeta\). This yields all the asserted boundary
conditions. The homotopy starts at the replaced section. Its difference
from the original section is computed below.
\end{proof}

\subsection{The integral class of a disk replacement}
\label{sec:homology}

We orient $\Sigma=\mathbb{P}^{1}(\mathbb{C})$ by its complex structure
and use integer coefficients throughout. The next lemma computes the
contribution from a single disk of Proposition~\ref{prop:graft}.

\begin{lemma}\label{lem:disk-class}
Fix a disk from Proposition~\ref{prop:graft} and suppress its index.
Let $D=D^{+}$ be the closed outer disk, $K=D^{-}$ its closed core,
and $B\subset Y$ its target coordinate ball.
On the oriented double $D\cup_{\partial D}(-D)$, let $u$ equal the
grafted map $s_\theta$ on the positive copy and $s$ on the negative
copy. Let $m_0,a_0,b_0$ be the point and Taylor coefficients denoted
by $m_i,a_i,b_i$ in the proposition, and let $g$ be the holomorphic
sphere $w\mapsto G(w;m_0,b_0)$. Then
\[
 u_*[D\cup_{\partial D}(-D)]=g_*[\Sigma]\quad\text{in } H_2(Y,\mathbb{Z}).
\]
\end{lemma}

\begin{proof}
The maps on the two copies agree along $\partial D$. Since $B$ is
contractible, the exact sequence of the pair gives an isomorphism
\[
 H_2(Y,\mathbb{Z})\longrightarrow H_2(Y,B;\mathbb{Z}).
\]
The negative copy and the annulus $D\setminus\operatorname{int}(K)$
map into $B$. Hence in relative homology the double is represented by
the image of $[K,\partial K]$ under the map
\[
 \zeta\longmapsto G(\sigma^2/\zeta;m_0+a_0\zeta,b_0).
\]
Replace $a_0\zeta$ by $t a_0\zeta$, $1\geq t\geq0$.
The parameter stays in the domain of $G$ on all of $K$.
On $\partial K$ we have $|w|=\sigma^2/(\sigma-h)\leq2\sigma$,
so the choice of the target ball keeps the boundary in $B$ for
the entire homotopy. This gives the same relative class as
$\zeta\mapsto g(\sigma^2/\zeta)$.

The map $\zeta\mapsto\sigma^2/\zeta$, taking $0$ to $\infty$, carries
$K$ biholomorphically onto the exterior disk
$\{|w|\geq\sigma^2/(\sigma-h)\}\cup\{\infty\}\subset\Sigma$. It preserves the complex
orientation. The complementary disk maps into $B$ under $g$, so the
relative class of this exterior disk is the image of $g_*[\Sigma]$ in
$H_2(Y,B;\mathbb{Z})$. The isomorphism above gives the claimed
identity and its positive sign.
\end{proof}

For the finite family of disks of Proposition~\ref{prop:graft}, choose
oriented fundamental chains of the disks and of the complement of their interiors
using a triangulation adapted to the boundary circles. When the
pushforwards by $s_\theta$ and $s$ are subtracted, the chains of the
complement cancel. On each disk the difference is the fundamental
cycle of the double pushed forward by the map in
Lemma~\ref{lem:disk-class}. Since $f$ is homotopic to $s_\theta$ on
all of $\Sigma$, summing gives
\begin{equation}\label{eq:integral-graft}
 f_*[\Sigma]=s_*[\Sigma]+\sum_{i=1}^{N}(g_i)_*[\Sigma]
 \qquad\text{in }H_2(Y,\mathbb{Z}).
\end{equation}
The target ball used for the relative calculation may differ from
disk to disk. Each term in \eqref{eq:integral-graft} is an absolute
integral class.

\subsection{The integral curve lattice}

\begin{proof}[Proof of Theorem~\ref{thm:main}]
Write $Y=X^{\mathrm{an}}$. A smooth projective rationally connected
complex variety is topologically simply connected
\cite[Corollary~4.18]{Debarre}. The integral Hurewicz theorem
therefore identifies $\pi_2(Y)$ with $H_2(Y,\mathbb{Z})$.
Let $\beta$ be any class in this group.

Choose $\varepsilon\in\{1,-1\}$ so that
\[
 e=\langle c_1(TY),\varepsilon\beta\rangle\geq0 .
\]
By Hurewicz and smooth approximation there is a smooth
$s:\Sigma\to Y$ with $s_*[\Sigma]=\varepsilon\beta$.
Complex vector bundles of rank $d$ on the two-sphere are classified,
as smooth complex bundles, by their first Chern number. Indeed, in
the clutching description the determinant induces an isomorphism
$\pi_1(\mathrm{GL}_d(\mathbb{C}))\to\pi_1(\mathbb{C}^*)$.
Thus $s^*TY$ admits a smooth complex-linear isomorphism from
\[
 V=\mathcal{O}_{\mathbb{P}^1}(e)\oplus
   \mathcal{O}_{\mathbb{P}^1}^{\oplus(d-1)} .
\]
This choice of holomorphic structure uses only the initial smooth bundle
$s^*TY$. It satisfies $H^1(\Sigma,V)=0$. Applying
Lemma~\ref{lem:jet} and Proposition~\ref{prop:graft}, and then
\eqref{eq:integral-graft}, gives
\[
 \beta=\varepsilon\left(f_*[\Sigma]-\sum_{i=1}^{N}(g_i)_*[\Sigma]\right).
\]
For a torsion class $\beta$ the Chern number already vanishes, so we
may take $\varepsilon=1$ and $V=\mathcal{O}_{\mathbb{P}^1}^{\oplus d}$.

By projectivity and GAGA \cite[\S19, Proposition~15]{Serre}, the holomorphic maps $f,g_i$
are analytifications of algebraic morphisms. A constant morphism
contributes zero. A nonconstant morphism $u:\mathbb{P}^1\to X$
factors through the normalization $C^\nu$ of its integral image
curve $C$. The finite map $\mathbb{P}^1\to C^\nu$ forces $C^\nu$
to have genus zero by Riemann--Hurwitz. Its degree is the
multiplicity of $[C]$ in $u_*[\mathbb{P}^1]$, both for algebraic
one-cycles and for their singular homology classes. The displayed
identity therefore expresses $\beta$ as an integral linear
combination of fundamental classes of integral rational curves.
Integral Poincar\'e duality identifies the resulting surjection
onto $H_2(Y,\mathbb{Z})$ with the surjectivity of the cycle class
map in the statement.
\end{proof}

In Voisin's notation \cite[\S1 and Remark~2.2]{VoisinCurve},
the quotient $Z^{2d-2}(X)$ of the integral
Hodge classes by the subgroup of algebraic classes is consequently
zero. The same holds for $Z^{2d-2}_{\mathrm{rat}}(X)$, where the
denominator is the subgroup generated by classes of rational curves.
An example of the torsion statement appears in
\cite[Example~4(2)]{KollarCurves}: on the Artin--Mumford threefold a
nonzero class of order two is the difference of the classes of two
smooth rational curves.

\begin{corollary}[The integral curve lattice]\label{cor:curve-lattice}
Let $X$ be a smooth projective rationally connected complex variety.
Write $\operatorname{CH}_1(X)_{\mathrm{hom}}$ for the kernel of the
integral cycle class map and set
$A_1^{\mathrm{hom}}(X)=\operatorname{CH}_1(X)/
\operatorname{CH}_1(X)_{\mathrm{hom}}$. Let $N_1(X)_{\mathbb Z}$ be the integral group of
one-cycles modulo numerical equivalence. Intersection with line bundles
induces an isomorphism
\[
N_1(X)_{\mathbb Z}\simeq\operatorname{Hom}(\operatorname{Pic}(X),\mathbb Z)
\]
and an exact sequence
\[
0\longrightarrow H_2(X^{\mathrm{an}},\mathbb Z)_{\mathrm{tors}}
\longrightarrow A_1^{\mathrm{hom}}(X)
\longrightarrow\operatorname{Hom}(\operatorname{Pic}(X),\mathbb Z)
\longrightarrow0.
\]
The sequence splits noncanonically.
\end{corollary}
\begin{proof}
For $\dim X=0$ the assertions are immediate. Otherwise, rational
connectedness gives $H^1(X,\mathcal O_X)=
H^2(X,\mathcal O_X)=0$. The exponential sequence and GAGA identify
$\operatorname{Pic}(X)$ with $H^2(X^{\mathrm{an}},\mathbb Z)$.
Since $H_1(X^{\mathrm{an}},\mathbb Z)=0$, the universal coefficient
theorem identifies the latter with
$\operatorname{Hom}(H_2(X^{\mathrm{an}},\mathbb Z),\mathbb Z)$.
The main theorem identifies $A_1^{\mathrm{hom}}(X)$ with
$H_2(X^{\mathrm{an}},\mathbb Z)$. The asserted homomorphism is
therefore the canonical map of a finitely generated abelian group to
its double dual. Its kernel is the torsion subgroup, and its target is
free. Its kernel on cycles is precisely numerical equivalence, since
numerical equivalence of one-cycles is tested by intersection with
line bundles.
\end{proof}

\begin{corollary}[Integral intersection functionals]\label{cor:dual-cycles}
Let $L_1,\ldots,L_\rho$ be a basis of $\operatorname{Pic}(X)$, where
$X$ is as in Corollary~\ref{cor:curve-lattice}. There are integral
linear combinations $z_1,\ldots,z_\rho$ of rational curves such that
\[
 L_i\cdot z_j=\delta_{ij}\qquad(1\leq i,j\leq\rho).
\]
If $\operatorname{Pic}(X)=\mathbb Z[L]$ with $L$ ample, then
\[
 \gcd\{L\cdot C:C\subset X\text{ an integral rational curve}\}=1.
\]
\end{corollary}
\begin{proof}
Apply Corollary~\ref{cor:curve-lattice} to the dual basis and then
Theorem~\ref{thm:main}. In rank one, the degrees of rational curves
therefore generate the whole group $\mathbb Z$.
\end{proof}

\section{Families of curves and the integral Lawson map}\label{sec:signedfamilies}
Write $Z_1(X)$ for the topological group of signed algebraic one-cycles and
$I_2(X)$ for integral flat two-cycles in the underlying compact manifold.
Integration gives a continuous injection. On the image of pairs of effective
Chow varieties of degree at most $M$, it is a homeomorphism onto the flat
image, by compactness and the Hausdorff property. We use the identification
of the Lawson homomorphism on $\pi_j$ with integration followed by
Almgren's isomorphism, as proved by Lima-Filho \cite{LimaFilhoCycle};
see also \cite[Theorem~7.4]{Almgren}.

\begin{lemma}[Signed parametric replacement]\label{lem:signed-param}
Let $X$ be smooth, projective and rationally connected over $\mathbb C$.
Let $p:E\to T$ be a smooth bundle of compact Riemann surfaces over a
closed oriented real surface, or a product $T\times\mathbb P^1$ with $T$
a compact smooth manifold. Suppose $s:E\to X$ is smooth and $s^*T_X$
has a smooth family of fibrewise Dolbeault operators $D_t$ with zero
first cohomology. The sweep $t\mapsto(s_t)_*[E_t]$ into $I_2(X)$ is
homotopic to the integration of a continuous map $T\to Z_1(X)$.
For $T=[0,1]$ one can fix the endpoint cycles if $s$ is stationary and
holomorphic on endpoint collars and $D_t$ is the natural operator there.
\end{lemma}
\begin{proof}
Use the fibre-holomorphic local addition of \cite[Lemma~4.1]{DGX}.
On a finite cover choose vertical holomorphic coordinates and
$D_t$-holomorphic frames depending smoothly on $t$. In local smooth
frames these are obtained on small disks by solving
$M=1-\mathcal T(B_tM)$ for $D_t=\bar\partial+B_t$, using the
Cauchy--Green operator of $C^0$ norm $O(r)$ on a disk of radius $r$.
For a varying complex structure one first takes smoothly varying
isothermal coordinates. Shrink charts around the compact set of centre
jets so that the families of \cite[Proposition~3.5]{DGX} have uniform
parameter and target-chart margins. Denote the local addition by $\Phi$.
Its Taylor expansion in a centred coordinate $\zeta$ has coefficients
$m(q),a(q),b(q)$ of $1,\zeta,\bar\zeta$, holomorphic in $q$.
All constants below are fixed on these larger charts before the disk
size is chosen.

Here is the local change permitting different sphere families on adjacent
parameter patches. Fix $0<\rho\leq\theta\ll1$ and an outer disk of radius
$(1+\theta)\rho$. On its core use
\[
 H_\lambda(\zeta,q)=
 G(\lambda\rho^2/\zeta\,;m(q)+a(q)\zeta,b(q)),\qquad 0<\lambda\leq1 .
\]
The value at the centre uses the coordinate at infinity. For $\lambda=0$
use $H_0=m(q)+a(q)\zeta$ in the target chart. At full scale match to
$\Phi$ on an annulus of width $2\theta\rho$ using a radial cutoff.
To deactivate a disk, first widen the annulus at full scale to inner
radius $\rho/2$, then decrease $\lambda$ to zero, then interpolate $H_0$
to $\Phi$ with the cutoff multiplied by a number decreasing to zero.
Reverse these phases to activate a disk. On an annulus of width $\tau$
at full scale the coordinate difference is
$b(q)(\rho^2/\zeta-\bar\zeta)+O(\rho^2)=O(\tau)$.
On the widened annulus the difference is $O(\rho)$ at every scale,
and the same bound holds throughout the disk in the last interpolation.
Cauchy estimates give these bounds also for the first parameter derivative
on a smaller ball. Thus on each interpolation region the parameter
derivative is uniformly invertible. The normalized coefficient
$A=(\partial_q\Phi_{\rm mod})^{-1}\bar\partial_z\Phi_{\rm mod}$ and its
first parameter derivative are uniformly bounded, since the cutoff
derivative is $O(1/\tau)$. Put $A=0$ on the holomorphic cores.
The formulas agree on collars. At a collapse the coefficients converge
uniformly, including on the wide annulus where $\lambda\rho^2/\zeta\to0$
with its first derivatives. Only the reconstructed maps on the cores
can bubble.

We describe the uniform choice of disks. In the product case take a
round height function $h$ on the sphere, normalized to $[0,1]$. For the surface bundle choose
a smooth $h:E\to(0,1)$ such that the first and second vertical
derivatives never vanish simultaneously. Jet transversality gives this
choice since the bad jets have real codimension five and $\dim E=4$.
A level of positive fibre area would have a density-one point where
both derivatives vanish. Compactness and continuity in bundle charts
therefore give a $\delta>0$ such that
$\operatorname{area}_{E_t}\{|h-u|\le4\delta\}<\theta$ for every $t,u$.
The round height has the same property. Use a sufficiently fine
triangulation of $T$ and a partition of unity $(w_j)$ subordinate to its
open vertex stars. On each star, in a smooth bundle trivialization, the
moving centred source charts have first derivatives within $O(\theta)$
of their reference values and the central jets remain in assigned jet
domains. This follows from compactness, the margins above and uniform
continuity, before choosing individual radii.
On a reference fibre of each star use a finite disjoint Vitali packing
of outer coordinate disks whose complement has area $<\theta$. Bound
each radius by $\theta$ and make the oscillation of $h$ on a transported
disk $<\delta/2$. In a varying fibre shrink radii by $1-C\theta$ before
transport in the moving coordinates. In the fixed smooth trivialization
the centres stay fixed and a boundary moves by $O(\theta\rho)$, so each
disk stays inside its original disjoint footprint. Uniform Jacobian bounds
and $\sum\rho_i^2=O(1)$ give uncovered area $O(\theta)$ on each fibre.

Set $u_j=\sum_{i\leq j}w_i$. Use packing $j$ only on the band
$u_{j-1}<h<u_j$. A disk is off when its centre has distance less than
$\delta$ from a band endpoint or is outside the band. It is fully on
at distance at least $2\delta$ inside the band. Interpolate by the
three activation phases in between. Modified disks lie strictly inside
their bands and use charts only where $w_j>2\delta$. At each parameter there are at most
$\dim T+2$ distinct band boundaries. Transition regions lie in their
$4\delta$-strips. Away from these strips the uncovered parts of the
active packings and the full-scale thin annuli have area $O(\theta)$,
the latter by disjointness and $\sum \rho_i^2=O(1)$. This also bounds
the fibre area where $A$ can be nonzero.

Use smooth fibre metrics and the right inverses
$Q_t=D_t^*(D_tD_t^*)^{-1}$. Vanishing of the cokernels and compactness
give continuous dependence in local trivializations and a common
$L^4\to W^{1,4}\to C^0$ bound. The map $v\mapsto-Q_t A(\cdot,v)$ on a
fixed small ball has size and Lipschitz bound $O(\theta^{1/4})$.
Its fixed points vary continuously in $W^{1,4}$. Each corrected map
$F_t=\Phi_{\rm mod}(\cdot,v_t)$ is holomorphic by the chain rule,
including on a core where $D_tv_t=0$.
For stationary holomorphic endpoint collars, close all disks there
before reaching the ends. In a natural frame the constant and linear
terms of the original coefficient vanish, so $b(q)=O(|q|^2)$.
Choose $\rho\le\theta^2$. Dividing the matching difference
$O(\tau |b(q)|+\rho^2)$ by $\tau\ge\theta\rho$ gives collar bounds
$O(\epsilon^2+\theta)$ and $O(\epsilon+\theta)$ on a parameter ball
of radius $\epsilon$, also valid at zero scale. These control even
simultaneous closures. Choose $\epsilon$ first, then $\theta$.
At an endpoint the solution is zero.

For $0\le l\le1$ reconstruct with $lv_t$. Subtract the pushforwards
of the spheres $G(w;m(q_i),b(q_i))$ of positive scale, where
$q_i=lv_t(c_i)$ in the centre frame. At zero scale omit that summand.
To check continuity, put $\mu=\lambda\rho^2$. Off a small disk about a
collapsing centre the main maps converge in $W^{1,4}$. On a smaller
fixed core the corrections converge with all vertical derivatives by
Cauchy estimates. In the coordinate $w=\mu/\zeta$ the maps converge
smoothly for $|w|\ge\eta$ to the indicated bubble. The intervening neck
$\mu/\eta\le|\zeta|\le\eta$ has derivative bounded by
$C(1+\mu/|\zeta|^2)$ and its image has area $O(\eta^2)$, uniformly for $\mu<\eta^2$.
Indeed its area is bounded by
$C\int_{\mu/\eta}^{\eta}(1+\mu/r^2)^2r\,dr
\le C'(\eta^2+\mu\log(\eta^2/\mu))\le C''\eta^2$.
The two missing caps have area $O(\eta^2)$. Test any convergent parameter
sequence against a smooth two-form $\omega$ on $X$. For fixed $\eta$,
strong $W^{1,4}$ convergence on the exterior gives convergence of the
pullback integrals there, and $C^1$ convergence on the rescaled inner
part gives the bubble integral. The sum of the neck and missing-cap
errors is at most $C\|\omega\|_\infty\eta^2$. Letting $\eta$ decrease
to zero identifies the weak limit. The holomorphic change of variable
counts the bubble with its complex orientation and full multiplicity.
There are only finitely many disks, so the argument applies to every
subsequence with a fixed set of collapsing branches, including
simultaneous collapses. Subtracting the active bubbles gives the same
weak limit on every such subsequence. The exterior, neck and rescaled
cap bounds also bound the mass of the main current and all bubble
currents separately. These integral cycles have zero boundary on a
compact manifold. Federer--Fleming compactness gives flat precompactness
\cite[\S\S7.1--7.3 and Corollary~8.13]{FFcurrents}.
On a bounded-mass family of integral cycles in a compact smooth
target the flat and weak limits agree \cite[Remark~1.10]{Almgren};
uniqueness of the weak limit thus yields joint
flat continuity. At $l=1$ the cycles are algebraic, and their masses
for the projective K\"ahler metric bound the effective degrees of
both parts separately. The difference map from the finite union of
bounded-degree pairs of Chow varieties has compact image in $Z_1(X)$.
Integration on this image is a continuous bijection onto a Hausdorff
subspace of flat cycles, so its inverse is continuous. This proves
Lawson continuity at the switches. Finally let $l$ decrease to zero and multiply all
scales by a common factor decreasing to zero. The same neck estimate
applies without solving another equation. At zero scale interpolate
the remaining chart-valued disks to the original disks. This is the
required flat homotopy.
\end{proof}

\begin{theorem}\label{thm:signedconseq}
For a smooth projective rationally connected complex variety $X$, the
image of the integral Lawson map $\Phi_{1,k}$ contains every spherical class in
$H_k(X,\mathbb Z)$ for $k\ge2$. It is surjective for $k=2,3,4$.
Moreover $\operatorname{Griff}_1(X)=0$. Every class in $H_4(X,\mathbb Z)$
is the sweep of an effective family of constant degree over a closed
oriented real surface.
\end{theorem}
\begin{proof}
Degree two is the integral curve theorem above. For $k>2$ represent a
spherical class on $S^{k-2}\times\mathbb P^1$ by composing its
representing sphere map with a smooth degree-one collapse supported
in a ball. The resulting map $F$ is constant on a product tube of a
constant section. Give $F^*T_X$ vertical Dolbeault operators. When
twisted by $a$ times the section their $H^1$ vanishes for all large
$a$, uniformly by Serre vanishing, upper semicontinuity and monotonicity
under effective twists. Put $r=\dim X>0$ and let a very free sphere at
the constant value have tangent degree $m>0$. Choose $m\mid a$ and
insert its $ra/m$-fold cover on the tube by a degree-one disk collapse.
The old and new maps agree on the exterior. The determinant winding on
the disk is $ra$, the same as for the twist, and determinant identifies
$\pi_1(GL_r(\mathbb C))$ with $\mathbb Z$. The relative disk identification
is independent of the base, so the corrected pullback tangent bundle is
smoothly isomorphic to the twist. The change of the fundamental sweep
factors on the doubled tube through a two-sphere and hence vanishes in
degree $k>2$. Lemma~\ref{lem:signed-param}, followed by translation by
the base value and the integral flat-cycle comparison, now gives the
required lift. The trace is $F_*[S^{k-2}\times\mathbb P^1]$: small
cells of the parameter give the compatible small fillings by their
products with the fibre. For $k=3$ the Hurewicz map surjects by
Whitehead's exact sequence and simple connectivity \cite[Ch.~III, \S10]{WhiteheadExact}.

For the Griffiths group consider two very free maps with the same
integral homology class. Simple connectivity and Hurewicz give a smooth
homotopy stationary at both ends. Over the interval trivialize the
underlying bundle in the parameter direction. Its acyclic endpoint
Dolbeault operators can be joined through acyclic operators. Indeed on
$\mathbb P^1$ all splitting degrees are at least $-1$. For $a-b\ge2$,
a nonzero extension obtained by scaling the extension class of
$0\to\mathcal O(b)\to\mathcal O(a-1)\oplus\mathcal O(b+1)\to
\mathcal O(a)\to0$ balances two summands (choose two generating
sections with no common zero). Repetition reaches the same balanced
type at either end. The smooth gauge group on $S^2$ is connected by
cellular obstruction theory, since $GL_r$ is connected and
$\pi_2(GL_r)=0$. The endpoint part of the lemma therefore joins the two
pushforward cycles in $Z_1(X)$, giving algebraic equivalence.

By \cite[Theorem~1.3 and Proposition~2.4]{TZ} one can write any
homologically trivial one-cycle modulo algebraic equivalence as $A-B$
for sums of very free maps: generate by rational curves, then smooth
each rational handle with very free teeth using twist of degree $-2$.
Attach the summands of each sum to the same very free handle through
their marked points, using \cite[Definition--Theorem~2.1(5)]{KollarFund}. For each tree the
normalization sequence gives $H^1(f^*T_X(-2p))=0$ at a smooth handle
point $p$, since each tooth evaluates surjectively at its attachment.
Unobstructed smoothing yields two very free maps in the same homology
class, algebraically equivalent respectively to the handle plus $A$
and plus $B$. Cancel the common handle.

For degree four the oriented bordism edge map surjects onto $H_4(X)$
since $\Omega_j^{SO}=0$ for $1\le j\le3$. Tube the components of a
representative together and perform surgery on disjoint loops normally
generating its fundamental group. Their oriented normal bundles are
trivial and the map to $X$ extends over the traces by simple
connectivity. This gives a simply connected closed oriented
four-manifold $M\to X$. By \cite[Theorem~18, pp.~6011--6012]{BKM} choose a surface
bundle with disjoint sections of squares $0,-1$ (base genus two and
fibre genus at least eight suffice). The fibre and square-zero
section span a unimodular hyperbolic plane $U$. The difference of
the two sections is an odd vector in its orthogonal complement.
Fibre summing with a product bundle over a surface of large genus
enlarges both indices of $U^\perp$ without changing the sections'
squares. Indeed products of two intersecting fibre loops with
symplectic pairs on the added punctured base give hyperbolic pairs
disjoint from the marked sections and a reference fibre. The
classification of odd indefinite unimodular lattices embeds the form
of $M$ as an orthogonal summand of $U^\perp$ by adjoining a nonempty
odd diagonal form of the remaining signature.
The four-dimensional realization theorem of Duan and Wang
\cite{DuanWang} gives a degree-one map $E\to M$ inducing this
embedding on free cohomology: the inclusion matrix $P$ satisfies
$P^{\mathsf T}Q_E P=Q_M$ for the intersection forms, and the target
$M$ is simply connected. If $b_2(M)=0$, use the
homotopy equivalence $M\simeq S^4$ and a disk collapse. The square-zero
section has zero image in $H_2(M)$ and hence is nullhomotopic there,
since the source is a surface and $M$ is simply connected. Homotopy
extension gives a map $E\to X$ constant on a product tube of the
section with the prescribed fundamental class. Give the oriented fibres
smoothly varying complex structures, standard on the tube. The twist
and insertion argument above, now using the divisor line bundle of the
section and its product framing on the tube, provides the acyclic
family of operators. Lemma~\ref{lem:signed-param} then gives a signed
surface family sweeping the prescribed class.

To express this by an effective family, index the finitely many local
disks with their assigned branches. Each bubble on its active set
extends to a nullhomotopic family $B_i$ on the whole parameter
surface: its central jet extends to the closure since the star weight
is bounded away from zero there. Choose the original jet neighborhoods
as coordinate polydisks with smaller closed polydisks for these
parameters, and extend from the closure by coordinatewise Tietze
extension and convex retraction. Add $\sum_i B_i$ to the signed
family. At each parameter only the main cycle and the inactive
bubbles remain. This is an effective continuous family of constant
degree and has the same sweep because the added family contracts.
Choose a branched covering $q:T\to\mathbb P^1$ from the oriented
parameter surface, equipped with a compatible complex structure.
For a family of cycles $A$ over $T$ put
\[
 (q_*A)(y)=\sum_{t\in q^{-1}(y)}\deg_t(q)\,A(t).
\]
This formula applies both to Lawson cycles and to integral flat
cycles. Near a branch value the local sheets coalesce with their
local degrees, so finite addition gives continuity, also for a homotopy
of families. Apply $q_*$ to the flat homotopy of
Lemma~\ref{lem:signed-param} and to the contractions of the added
bubble families $B_i$. After translation by the value at a base point,
the integrated two-sphere obtained from the effective family is
therefore homotopic to the based transfer of the original smooth
sweep $t\mapsto s_*[E_t]$, where $s:E\to X$ is the map to which the
lemma was applied. A constant family transfers to a constant family
and disappears under this translation.

Compute the Almgren class on the smooth sweep. Triangulate
$\mathbb P^1$ with the branch values among the vertices and subdivide
so the lifted cells lie in bundle charts. Over each edge and face,
push forward by $s$ the chains of the fibre bundles over its lifts.
Their oriented boundaries give the compatible fillings, with the
local multiplicities at the vertices prescribed by $q_*$. Refining
the triangulation makes these filling chains small. Each lifted
oriented face occurs once, so their sum represents $s_*[E]$.
The based Lawson two-sphere therefore has the prescribed image.
\end{proof}

\subsection{Filling loops with a prescribed boundary}
\begin{proposition}\label{prop:relative-curve-fill}
Let $C$ be a smooth connected projective curve and let $X$ be smooth,
projective and rationally connected over $\mathbb C$. Suppose a smooth
loop of holomorphic maps $u_t:C\to X$ bounds a smooth disk of maps $s_t$,
stationary radially on a boundary collar. For an effective divisor $D$ on
$C$ assume $s_t$ is holomorphic near $D$ on a common neighborhood.
If $H^1(C,u_t^*T_X(-D))=0$ on the boundary and
$\chi(C,s_t^*T_X(-D))>0$, the exact loop $(u_t)_*[C]$ bounds a disk in
$Z_1(X)$. Its corrected main maps agree with $s_t$ on $D$.
\end{proposition}
\begin{proof}
Give $V=s^*T_X(-D)$ vertical Dolbeault operators, natural near the
boundary and near $D$, by affine interpolation. In the space of
operators, the incidence of an operator with a projective nonzero
holomorphic section of $V^\vee\otimes K_C$ has projection of real
Fredholm index $-2(\chi(V)+1)$. Indeed the unprojectivized operator on
the dual has complex index $-\chi(V)$. Its universal section equation
is transverse: a nonzero element of its cokernel corresponds by
duality to a holomorphic section of $V$. Away from $D$, choose a point
at which both sections are nonzero. Endomorphism-valued perturbations
in a small disk there detect the pairing. Normalizing sections in
$L^2$, elliptic estimates give compactness over the compact parameter
disk. Finitely many local perturbation directions therefore suffice
at all solutions and at solutions of sufficiently small perturbations.
Apply finite-dimensional parametric transversality to this reduced
family, relative to the acyclic boundary collar. Since
$2<2(\chi(V)+1)$, the incidence is avoided and all operators are acyclic.

Use the packing proof of Lemma~\ref{lem:signed-param} on the fixed curve
with a Morse height rescaled into $[0,1]$, and a triangulation relative to
the parameter boundary. Keep small coordinate disks about $D$ unmodified.
There the original coefficient $A(z,v)$ has zero constant and linear
terms in a natural frame. Near a point of multiplicity $a$, its normalized
twisted version $z^{-a}A(z,z^aq)$ thus extends smoothly and has size
$O(|q|^2)$ with derivative $O(|q|)$. The same estimates hold on the
protected open. Elsewhere the small-area estimate applies, with all disks
closing on the stationary collar as in the lemma. The resulting uniform
contraction gives solutions on the twisted bundle. They vanish as target
corrections along $D$. At the boundary all disks are off and the fixed
point is zero. Signed subtraction gives an actual filling with the
stated boundary.
\end{proof}

\begin{theorem}\label{thm:fixedcurvefill}
Let $X$ be a smooth projective rationally connected complex variety of dimension at least three. For a fixed smooth connected projective curve $C$
let $u:S^1\times C\to X$ be a smooth family of holomorphic maps with
$H^1(C,u_t^*T_X)=0$ for every $t$. If $u_*[S^1\times C]=0$, the
exact loop of pushforward cycles bounds a continuous disk in $Z_1(X)$.
\end{theorem}
\begin{proof}
We first record how to kill the kernel of $\pi_3(W)\to H_3(W,\mathbb Z)$
for any smooth projective rationally connected $W$ of dimension at least
three. Add two distinct fixed points to $W$ minus those points, and
map into a smooth projective resolution $P$ of the main component of
$\mathrm{Hilb}^3(W)$, an isomorphism over the smooth locus. Call the
induced map $J$. Puncturing preserves $\pi_2,\pi_3$ and $H_3$ by
general position. Choose finitely many very free curves generating
$H_2(W)$ using the integral curve theorem and comb smoothing as above.
They deform to pairwise disjoint embeddings $A_i$ by two-point and
first-jet transversality. The exceptional directions of a double point
form $\mathbb P(T_xW)$ in the smooth locus with a third distinct
support \cite[\S2]{BFRHilbert}. Write $e$ for the class of a line in
these directions, independent of the supports and the line. For
$a_i=[A_i]$ one has $J(a_i)=l_i+e$, where $l_i$ is a line of
$\mathrm{Hilb}^2(A_i)=\mathbb P^2$ with the third point fixed.
Indeed, move one fixed point on a disk transverse to $A_i$. Blow up
the unique collision point on $A_i$ times this disk. The central fibre
has the strict transform, mapping to $l_i$, and the exceptional line
of collision directions, each of multiplicity one. This specializes
the moving two-point cycle and proves the relation in $\pi_2$, by
Hurewicz since $P$ is rationally connected.

For $\gamma(a)=a\circ\eta$ with $\eta$ the Hopf map, both
$\gamma(l_i)$ and $\gamma(e)$ vanish, since each line lies in a
projective plane. The Whitehead brackets $[J(a_i),e]$ and
$[J(a_i),J(a_j)]$ for $i\ne j$ vanish: their axes extend across a
product, using respectively a double point supported off $A_i$, or
points on the two disjoint curves and a third fixed point.
For the first product, choose the support of the double point off $A_i$.
A fixed infinitesimal double point there deforms to two distinct fixed
points away from $A_i$; the moving-$A_i$ axis therefore represents
$J(a_i)$, while variation of the tangent direction gives the $e$ axis.
Since $[e,e]=\pm2\gamma(e)=0$, the quadratic addition law gives
$\gamma(J(a_i))=\gamma(J(a_i+a_j))=0$.
Whitehead's exact sequence \cite[Ch.~III, \S\S10, 13]{WhiteheadExact} identifies the
Hurewicz kernel with the image of the universal quadratic group on
$\pi_2(W)$, generated by these Hopf composites and pairwise terms.
Thus $J$ kills the kernel integrally.

Return to $X$. Choose very free representatives $v_j$ of a finite
generating set $a_j$ of $H_2(X)$, with images mutually disjoint and
disjoint from $u(S^1\times C)$, by evaluation transversality since
$2+3<2\dim X$. For $\theta(a)=u_*([S^1]\times a)$ on $H_1(C)$
choose integer homomorphisms $\lambda_j$ with
$\sum_j\lambda_j(a)a_j=-\theta(a)$, using freeness of $H_1(C)$.
Realize each $\lambda_j$ by a loop of pencils $r_{j,t}:C\to\mathbb P^1$
of the same sufficiently large degree $d$. Clutch a degree-$d$ line
bundle along $S^1$ by a circle-valued function with the prescribed
mixed Chern class, fixed at a chosen mark $p$. Interpolate its
Dolbeault operators with stationary ends. For $d\ge2g+1$ the spaces
of sections form smooth bundles and sections vanishing at $p$ generate
at every other point. Choose a smoothly varying pair of sections
with values $(1,0)$ at $p$ and no common zero: the joint zero condition
has real codimension four on the three-dimensional parameter-source
product. These pencils have mixed traces $\lambda_j$. The maps
$v_jr_{j,t}$ have constant cycle, zero degree-three trace, and
acyclic tangent pullback for sufficiently large $d$.

Record $u_t$ and the auxiliary maps in their ordered configuration
space, then project to a smooth resolution $W$ of the symmetric
product which is unchanged over distinct configurations. Its dimension
is at least six. There the tangent splits on the ordered cover, so the
resulting loop $y_t$ has acyclic pullback tangent. The ordered open
has the same $H_2,H_3$ as the product by general position. K\"unneth,
simple connectivity and symmetry show that the degree-three trace is
zero and the mixed traces are all zero in $W$. This variety is
rationally connected. Evaluation at $p$ is a mapping-space fibration,
so the loop lifts up to homotopy to a based loop by simple connectivity.
Restrict further to a one-vertex one-skeleton of $C$. Its mapping
space is a product of copies of $\Omega W$; the class of the loop there
is exactly the list of mixed traces by Hurewicz: on each edge, cap
the two copies of its based loop by the same nullhomotopy in $W$.
The resulting sphere has the homology class of the mixed torus.
The restriction is
therefore null, and the fibration for restriction shows that the loop
is represented by insertion of a class $\alpha\in\pi_3(W)$ in a small
disk of the two-cell, with no parameter variation elsewhere. Indeed,
once a filling of the attaching loop is fixed, its space of fillings
is homotopy equivalent to $\Omega^2W$. The degree-three trace of
the insertion equals the Hurewicz image of $\alpha$, hence is zero.

Take two fixed maps $e_i:C\to W$ obtained from very free curves
by sufficiently high degree pencils. Choose their images pairwise
disjoint and disjoint from the homotopy just constructed, using
$2+4<2\dim W$. Their tangent pullbacks are acyclic of arbitrarily
large Euler characteristic. In a smooth resolution $P$ of the main
component of $\mathrm{Hilb}^3(W)$, the unordered triple
$(y_t,e_1,e_2)$ therefore gives a loop with acyclic pullback and
positive Euler characteristic. Homotope the first entry to its disk
insertion, then precompose the two fixed maps with a smooth map of $C$
collapsing that small disk and homotopic to the identity. All entries
remain distinct. The varying part now inserts $J(\alpha)$ and is
nullhomotopic by the first part of the proof. Smooth a filling relative
to a stationary collar and apply Proposition~\ref{prop:relative-curve-fill}
with $D=0$. The two Hilbert--Chow and symmetric-product correspondences
induce continuous graph maps on signed cycle spaces
\cite[Definition~1.3 and (1.3.2)]{FriedlanderMazurSingular}.
First apply the incidence map from $P$ to cycles on $W$ and translate
by $-(e_1)_*[C]-(e_2)_*[C]$. The boundary is now the loop
$(y_t)_*[C]$. Next apply the incidence map associated with
$W\to\mathrm{Sym}^{N}(X)$, where $N$ is the number of entries in the
ordered configuration defining $y_t$. Each auxiliary entry $v_jr_{j,t}$
contributes the constant cycle $d(v_j)_*[\mathbb P^1]$ because
$\deg r_{j,t}=d$. Translating the disk by the negative of their sum
leaves exactly $(u_t)_*[C]$ on its boundary.
\end{proof}

\begin{corollary}\label{cor:doublecurvefill}
In Theorem~\ref{thm:fixedcurvefill} the sources may form a smooth bundle
$\mathcal C\to S^1$ of connected compact Riemann surfaces if they carry
a smooth family $r_t:C_t\to\mathbb P^1$ of holomorphic degree-two maps
to a fixed line. Assume $H^1(C_t,u_t^*T_X)=0$ and
$u_*[\mathcal C]=0$.
\end{corollary}
\begin{proof}
Embed the curves simultaneously in a fixed $\mathbb P^N$ by the complete
systems of $r_t^*\mathcal O(k)$ for large $k$, trivializing their section
bundle on the circle. Write $w_t=(u_t,e_t):C_t\to W=X\times\mathbb P^N$.
The Euler sequence gives $H^1(C_t,w_t^*T_W)=0$; its sweep is zero by
K\"unneth and $H_1(X)=0$. The graphs of $(r_t,w_t)$ are finite flat of
degree two over the fixed line and give a smooth loop of maps
$f_t:\mathbb P^1\to Y=\mathrm{Hilb}^2(W)$. At a branch point this follows
from the local simple branch coordinate $z\mapsto z^2$.
The normal bundle $N_t$ of the graph satisfies
$f_t^*T_Y=(r_t)_*N_t$ by the tangent description of the Hilbert scheme
on each complete intersection length-two fibre. The derivative of
$r_t$ embeds $T_{C_t}$ into $r_t^*T_{\mathbb P^1}$ with torsion
cokernel. The normal sequence and finiteness of $r_t$ thus give
$H^1(\mathbb P^1,f_t^*T_Y)=0$.

Hilbert--Chow induces an integral $H_3$ isomorphism. Its map of pairs
with exceptional divisor $\mathbb P(T_W)$ and diagonal $W$ induces
relative homology isomorphisms by collapse. The map on $H_3$ of the
two closed loci is an isomorphism by the projective bundle formula.
The kernel on $H_2$ is generated by a fibre line, and injects into
$H_2(Y)$ by its intersection $-2$ with the exceptional divisor
\cite[\S2]{BFRHilbert}. The pair sequences give the assertion.
The incidence trace $H_3(\mathrm{Sym}^2W)\to H_3(W)$ is an isomorphism:
since $W$ is simply connected, the reduced symmetric square is
$3$-connected by \cite[Theorem~1.3]{KallelSP}. The relative
homology sequence therefore makes addition of a fixed point
surjective on $H_3$. Incidence is its left inverse: on a positive-degree
class the moving entry contributes the identity and the constant entry
contributes zero \cite[Definition~1.3 and (1.3.1)]{FriedlanderMazurSingular}.
On the family $f_t$ incidence gives the sweep $w_*[\mathcal C]$, by
lifting oriented three-simplices outside the branch link to the two
sheets, each with multiplicity one. Thus the sweep in $Y$ vanishes.
The variety $Y$ is smooth projective and rationally connected.
Theorem~\ref{thm:fixedcurvefill} fills its loop. The incidence graph map
followed by projection to $X$ takes the filled boundary to $(u_t)_*[C_t]$.
\end{proof}

\section{First jets and traces from a fixed sphere}\label{sec:firstjets}

\subsection{A periodic first-jet criterion in degree three}

Fix $0\in\mathbb P^1$ and a nonzero tangent vector $\partial_w$ there.
For a smooth projective variety $X$, let $\mathcal R(X)$ be the open
locus of morphisms $g:\mathbb P^1\to X$ satisfying
\[
 H^1(\mathbb P^1,g^*T_X(-2))=0.
\]
Thus $g^*T_X$ is ample.  First-jet evaluation is the holomorphic
submersion
\[
 j^1:\mathcal R(X)\longrightarrow T_X,
 \qquad g\longmapsto \bigl(g(0),dg_0(\partial_w)\bigr).
\]
The zero tangent vector is allowed.  Submersivity follows from the
cohomology sequence for the first infinitesimal neighbourhood of $0$;
the tangent space to the morphism scheme is $H^0(g^*T_X)$.

Say that $X$ satisfies the \emph{periodic first-jet lifting condition}
if every smooth loop $\gamma:S^1\to T_X$ admits a smooth loop
$g:S^1\to\mathcal R(X)$ such that $j^1\circ g=\gamma$.
This is a global condition on a space of rational curves.  It is not
part of the definition of rational connectedness.
\begin{lemma}[A sufficient connected-fibre condition]
\label{lem:v9-jet-connected-fibres}
Suppose a smooth finite-type parameter space $P$ carries a family
of maps in $\mathcal R(X)$ and its first-jet evaluation
$e:P\to T_X$ is a surjective submersion with path-connected
fibres.  Then $X$ satisfies the periodic first-jet lifting condition.
\end{lemma}

\begin{proof}
Pull back $e$ along a smooth loop.  Cover its parameter circle by
finitely many arcs with local sections.  At each overlap choose a
path in the common fibre joining the values of the adjacent
sections.  Submersion charts along this compact path, or a local
horizontal vector field, extend it to a family of paths over a
smaller overlap.  Composing with a smooth cutoff on that overlap
joins the two sections.  Choose disjoint transition intervals and
perform this construction cyclically.  The result is a smooth
periodic section of the pullback, hence the required lift.
No properness or assertion of a global Ehresmann fibration is used.
\end{proof}
\subsection{Geometrically connected jet families on a dense open set}

The periodic hypothesis can be approached algebraically.  The following
statement does not require rational simple connectedness.  Its conclusion
holds on a dense open subset of the tangent bundle, rather than necessarily
on the whole tangent bundle.

\begin{proposition}[A family over generic first jets]
\label{prop:v10-generic-jets}
Let $X$ be a smooth projective rationally connected complex variety of
dimension at least two.  There are a nonempty Zariski open subset
$U\subset T_X$, invariant under multiplication by $\mathbb C^*$, a smooth
complex variety $P$, and a family
$F:\mathbb P^1\times P\to X$ with the following properties.
Every $F_p$ is very free, and
\[
 e:P\longrightarrow U,\qquad
 p\longmapsto\bigl(F_p(0),d(F_p)_0(\partial_w)\bigr)
\]
is smooth and surjective with geometrically irreducible fibres.
One can take $U$ disjoint from the zero section.  In particular, every
smooth loop in $U$ admits a smooth periodic lift to this family.
\end{proposition}

\begin{proof}
Let $K=\mathbb C(T_X)$, and let $(x,v)$ be the generic first jet; in
particular $v\ne0$.  Blow up the $K$-point $x$ of $X_K$, writing
$\pi:Y\to X_K$.  The direction $[v]$ determines a $K$-point $q$ of the
exceptional divisor $E$.  The smooth projective variety $Y$ is
geometrically rationally connected.  Koll\'ar's theorem on families of pointed very free curves
\cite{KollarFamilies2003} gives a smooth geometrically
irreducible $K$-variety
\[
 W\subset\operatorname{Hom}(\mathbb P^1_K,Y;0\mapsto q)
\]
which is open in the indicated morphism scheme and whose members are
very free.  Only these properties of that theorem are used.

For $h\in W$, the derivative of $\pi\circ h$ at $0$ lies in the line
$Kv$.  Write it as $\lambda(h)v$.  This defines a regular function
$\lambda$ on $W$.  Its nonvanishing locus is nonempty.  Indeed, the
derivative evaluation in the fixed-value morphism scheme is a submersion
at each very free map, because
$H^1(\mathbb P^1,h^*T_Y(-2[0]))=0$; a derivative not tangent to $E$
therefore occurs on a nonempty open subset.  Replace $W$ by
$W^{\circ}=\{\lambda\ne0\}$.

Set
\[
 f_h(w)=\pi\bigl(h(\lambda(h)^{-1}w)\bigr).
\]
This is an algebraic family with first jet exactly $(x,v)$.  Each map
$\pi\circ h$ is very free.  To verify this, $h$ is not contained in $E$,
so the differential of the blowup gives an injection of vector bundles
on $\mathbb P^1$ with torsion cokernel,
\[
 0\longrightarrow h^*T_Y\longrightarrow(\pi\circ h)^*T_X
 \longrightarrow T\longrightarrow0.
\]
After twisting by $-2[0]$, the left term has vanishing $H^1$ and the
torsion sheaf has vanishing $H^1$.  Thus the middle term has vanishing
$H^1$ as well.  Reparametrization preserves this property.

Spread this finite-type family out from $\operatorname{Spec}K$ to a
nonempty open $U_0\subset T_X\setminus X$.  After shrinking $U_0$, its
parameter morphism $P_0\to U_0$ is smooth and surjective with
geometrically irreducible fibres.  The family is defined on
$\mathbb P^1\times P_0$, its first-jet evaluation equals the parameter
morphism, and all its members are very free.  These assertions follow
by spreading the finite presentation and then shrinking the base;
the generic fibre is precisely the smooth geometrically irreducible
variety $W^{\circ}$.

To make the open set invariant under changes of source coordinate,
put $U=\mathbb C^*U_0$ and $P=P_0\times\mathbb C^*$.  For $(p,a)\in P$
use the curve $w\mapsto F_p(aw)$ and let $e(p,a)=a\,e_0(p)$.
This morphism is smooth and surjective.  For $y\in U$, the projection
of $e^{-1}(y)$ to the second factor has base
\[
 A_y=\{a\in\mathbb C^*:a^{-1}y\in U_0\},
\]
a nonempty open subset of $\mathbb C^*$, and its fibres are the
geometrically irreducible fibres of $P_0\to U_0$.  Smoothness and
geometric irreducibility of these fibres show that $e^{-1}(y)$ is
geometrically irreducible.  This argument also works after extension
of the residue field, so it proves the assertion for geometric fibres.
The periodic lifting assertion follows from
Lemma~\ref{lem:v9-jet-connected-fibres}, applied with base $U$.
\end{proof}

For a smooth three-dimensional trace, a complex codimension-two
bound on the complement of \(U\) suffices to arrange that all its
vertical antiholomorphic jets lie in \(U\). In a local frame the jet
projection to \(T_X\) is a submersion and the inverse strata have
real codimension at least four. Apply jet transversality
\cite[Chapter~II, Theorem~4.9]{GolubitskyGuillemin}. The proposition
only guarantees a dense open. The signed construction of
Lemma~\ref{lem:signed-param} permits changes of family at a collapsing
disk and applies also when this codimension bound is unavailable.

\newpage
\subsection{The exact index for traces from a fixed sphere source}

\begin{proposition}\label{prop:v9-fixed-sphere-index}
Let $1\leq r\leq n$.  In $H_{2r}(\mathbb P^n,\mathbb Z)$, let
$T_{2r}^{\mathrm{prod}}$ be the subgroup generated by
\[
 F_*\bigl(\alpha\times[S^2]\bigr),
 \quad F:B\times S^2\to\mathbb P^n\text{ continuous},
 \quad \alpha\in H_{2r-2}(B,\mathbb Z),
\]
where $B$ ranges over finite CW complexes.  Then
\[
 T_{2r}^{\mathrm{prod}}=r\mathbb Z[\mathbb P^r].
\]
The same subgroup is obtained if the generating families include
only algebraic maps $\mathbb P^{r-1}\times\mathbb P^1\to\mathbb P^n$.
\end{proposition}

\begin{proof}
It suffices to consider a connected component of $B$.
If $h=c_1(\mathcal O_{\mathbb P^n}(1))$ and $u$ is the positive
generator of $H^2(S^2,\mathbb Z)$, the integral K\"unneth formula gives
\[
 F^*h=\eta+a u,
 \qquad\eta\in H^2(B,\mathbb Z),\quad a\in\mathbb Z.
\]
Since $u^2=0$, one has
\[
 \left\langle h^r,F_*(\alpha\times[S^2])\right\rangle
 =ra\langle\eta^{r-1},\alpha\rangle.
\]
Thus every trace is divisible by $r$.

Conversely, on $\mathbb P^{r-1}\times\mathbb P^1$ the line bundle
$\mathcal O(1,1)$ is very ample.  Choose $r+1$ general sections
with no common zero.  They define a morphism to $\mathbb P^r$;
it is finite, since the pullback of $\mathcal O(1)$ is ample.
Its degree is
\[
 \int_{\mathbb P^{r-1}\times\mathbb P^1}(h_1+h_2)^r=r.
\]
Composing with a linear embedding into $\mathbb P^n$ realizes
$r[\mathbb P^r]$ as an algebraic product-family trace.
\end{proof}

\begin{remark}
For maps $(S^2)^r\to\mathbb P^n$, the same calculation gives the
stronger divisibility $r!$ in degree $2r$, and a general projection
of the Segre embedding $(\mathbb P^1)^r$ realizes degree $r!$.
Neither divisibility holds for arbitrary nontrivial sphere bundles:
the family of lines through a point of $\mathbb P^r$ has universal curve
$\operatorname{Bl}_p\mathbb P^r\to\mathbb P^{r-1}$, and its
evaluation has degree one.  Thus nontrivial universal curves are
already indispensable on projective space.  The index concerns fixed product sources.
\end{remark}

\medskip\noindent\textit{AI disclosure.} 
GPT-6.2 Sol  was used in developing and the proof  the manuscript. They take responsibility for the text and the mathematical arguments. A version of this work was submitted to arXiv and others on November 20, 2026.

\end{document}